\documentclass[12pt,reqno]{amsart}

\usepackage{pgfplots}
\pgfplotsset{compat=1.18}

\usepackage{amsfonts,amsmath,amsthm}
\usepackage{amssymb,epsfig}
\usepackage{enumerate} 
\usepackage{comment}

\usepackage{tikz}
\usetikzlibrary{decorations.markings, arrows.meta}

\usepackage[text={425pt,650pt},centering]{geometry}
\usepackage{graphicx}
\usepackage{epsfig}
\usepackage{tikz}
\usepackage{caption}
\usepackage{color} 
\definecolor{vert}{rgb}{0,0.6,0}

\usepackage{ulem}

\numberwithin{figure}{section}

\theoremstyle{plain}
\newtheorem{thm}{Theorem}[section]
\newtheorem{ass}[thm]{Assumption}

\newtheorem{lem}[thm]{Lemma}
\newtheorem{cor}[thm]{Corollary}
\newtheorem{prop}[thm]{Proposition}
\theoremstyle{remark}
\newtheorem{rem}{\bf{Remark}}
\numberwithin{equation}{section}

\newcommand{\N}{\mathbb{N}}

\newcommand{\R}{\mathbb{R}}

\newcommand{\T}{\mathbb{T}}
\newcommand{\Z}{\mathbb{Z}}

\newcommand{\cB}{\mathcal{B}}

\newcommand{\cH}{\mathcal{H}}
\newcommand{\cL}{\mathcal{L}}
\newcommand{\cM}{\mathcal{M}}

\newcommand{\X}{\mathbb{X}}
\newcommand{\Y}{\mathbb{Y}}

\newcommand{\TT}{\T_{\rm T}}

\newcommand{\Li}{ L^{\infty}}

\newcommand{\ccone}{ C\left ( [0,T]; C^1\left( \T \right) \right)}

\newcommand{\al}{\alpha}

\newcommand{\del}{\delta}
\newcommand{\ep}{\varepsilon}

\newcommand{\abs}[1]{\left| #1 \right|}
\newcommand{\norm}[1]{\left \| #1 \right\|}

\newcommand{\xep}{x_\varepsilon}
\newcommand{\yep}{y_\varepsilon}

\newcommand{\tep}{t_\varepsilon}
\newcommand{\psuperjet}{{\overline P}^{2,+}}
\newcommand{\psubjet}{{\overline P}^{2,-}}
\newcommand{\rep}{r_\ep}

\renewcommand{\emph}[1]{\textit{#1}}

\usepackage{url}

\begin{document}

\title[Convergence of a frozen-diffusion iteration]{Geometric convergence of a frozen-diffusion iteration for forced graph mean curvature flow}

\author[A.D. Calderon]
{Adrian D. Calderon}

\thanks{
The work of AC was partially supported by the RTG: Analysis and Partial Differential Equations at the University of Wisconsin, NSF DMS-2037851.
}

\address[Adrian D. Calderon]
{
Department of Mathematics, 
University of Wisconsin--Madison, 480 Lincoln Drive, Madison, WI 53706, USA}
\email{adrian.calderon@wisc.edu}

\date{\today}


\begin{abstract}
We study a frozen-diffusion iterative scheme for a forced graph mean curvature equation in one periodic space dimension with Lipschitz forcing and $C^{1,1}$ initial data. We establish existence and uniqueness of the viscosity iterates and uniform regularity on arbitrary finite time horizons. We also provide a quantitative geometric convergence rate and an a posteriori error estimate. The limiting viscosity solution belongs to $C([0,T];C^1(\T))$, with bounded weak derivatives $u_{xx}$ and $u_t$. 
\end{abstract}

\maketitle


\section{Introduction}
We are interested in the forced graph mean curvature flow in one spatial dimension:
\begin{equation} \label{eq: original pde}
\left\{
\begin{aligned}
    &u_t + \left( c(x) - \partial_x \left(\frac{u_x}{(1+\abs{u_x}^2)^{1/2}} \right) \right) (1+\abs{u_x}^2)^{1/2} = 0 &&\text{ in } \T\times(0,T]\\
    &u(x,0) = g(x)  &&\text{ on } \T,
\end{aligned}
\right.
\end{equation}
with arbitrary finite terminal time $T>0$, initial data $g$, and the competing geometric forcing $c$. Here, $g,c: \T \to \R$ are given. Note that $\T = \R/\Z$ is the flat one-dimensional torus. We can rewrite \eqref{eq: original pde} as 
\begin{equation} \label{cauchy}
\left\{
\begin{aligned}
    &u_t - a(u_x)u_{xx} + c(x) h(u_x) = 0 &&\text{ in } \T\times(0,T]\\
    &u(x,0) = g(x)  &&\text{ on } \T,
\end{aligned}
\right.
\end{equation}
where $a(p):=\frac{1}{1+p^2}$ and $h(p):= \sqrt{1 + p^2}$.
\subsection{The frozen-diffusion iteration}
We will construct an iterative scheme to solve \eqref{cauchy}. For our chosen iterative method, we freeze the diffusion coefficients and solve the frozen-diffusion equation. Thus, we have reduced the problem to solving a sequence of semilinear parabolic equations. We will show later that these equations are actually uniformly parabolic given that our initial data and geometric forcing satisfy some regularity threshold. 

We initialize the frozen-diffusion iterative scheme with
\[
u^0 \equiv g. 
\]
Let us denote the sequence of successive solutions to each frozen equation by $\{u^k\}_{k\ge1}$. We solve for $u^{k+1}$ recursively by the following semilinear parabolic equation 
\begin{equation} \tag{$S_{k}$} \label{iter}
    \left\{
    \begin{aligned}
        & u^{k+1}_t - a(u^k_x)u^{k+1}_{xx} + c(x) h(u^{k+1}_x)  = 0 &&\text{ in } \T\times(0,T]\\
    &u^{k+1}(x,0) = g(x)  &&\text{ on } \T.
    \end{aligned}
    \right.
\end{equation}
We will show that iteratively solving \eqref{iter} acts as a selection mechanism for approximants to the solution to \eqref{cauchy}. See Theorem \ref{thm main} for the exact statement. In this paper, we will consider a viscosity solution framework and thus a necessary level of regularity of each prior iterate must be met in order to guarantee existence of a next viscosity iterate. This will be discussed further in the next section. Indeed, Proposition \ref{prop: regularity}, proved below using only Assumptions \ref{ass1} and \ref{ass2}, constructs the iterates and shows that, for $\TT := \T\times(0,T)$, 
\[
 u^k\in C([0,T];C^1(\T)),\qquad
 \sup_{k\geq0}\bigl(\|u^k_{xx}\|_{L^\infty(\TT)}
                    +\|u^k_t\|_{L^\infty(\TT)}\bigr)<\infty.
\]


\subsection{Some assumptions and notation}
The following assumptions are always enforced:
\begin{ass} \label{ass1}
    Let $g\in C^{1,1}(\T)$ and $c\in C^{0,1}(\T)$.
\end{ass}
\noindent Moreover, we will always assume that the initial seed or guess to the iterative scheme is chosen as follows:
\begin{ass} \label{ass2}
    Let $u^0\equiv g$.
\end{ass}
Denote $\abs{x-y} := d_\T(x,y)$ for simplicity, unless otherwise specified. Derivatives $u^k_{xx}$ and $u^k_t$
are understood as weak derivatives. We index the solved equations by $k\geq0$.

In this paper, we want to establish geometric convergence on an arbitrary finite time interval $[0,T]$. In order to circumvent any small-time condition for the contraction argument, we will introduce a useful equivalent norm. We consider a discounted $L^\infty$-norm, which will allow a contraction in this new norm without requiring a smallness condition on $T>0$. For $\mu>0$ we define 
\[
\norm{f}_\mu : = \sup_{t\in[0,T]}e^{-\mu t}\norm{f(\cdot,t)}_{\Li(\T)}.
\]
Moreover, we have the equivalence
\begin{equation} \label{equivalent norm}
\norm{f}_\mu\le \norm{f}_{\Li(\TT)} \le e^{\mu T} \norm{f}_\mu. 
\end{equation}



\subsection{Main Results}
We state the well-posedness, uniform regularity, and geometric convergence. For ease of readability, set
\[
 X_T=C([0,T];C^1(\T)),\qquad
 \|w\|_{X_T}:=\|w\|_{L^\infty(\TT)}
                  +\|w_x\|_{L^\infty(\TT)}.
\]
\setcounter{thm}{0}
\begin{thm}
\label{thm main}
Let $T>0$ and $\mu = \max\left\{\frac{8(\cM)^2}{\lambda}, 2\left(\norm{c_x}_{\Li(\T)} + \norm{c}_{\Li(\T)} \cM \right) \right\}$. Then the following hold:
\begin{enumerate}[(i)]
 \item The equations \eqref{iter}, for $k\geq0$, define a unique
 sequence of periodic viscosity solutions $u^k\in X_T$. Furthermore, there are finite constants $\cL,\cM,\cB>0$, independent of $k$, such that
 \[
  \begin{aligned}
   \sup_{k\geq0}\|u_x^k\|_{L^\infty(\TT)}&\leq \cL,\\
   \sup_{k\geq0}\|u_{xx}^k\|_{L^\infty(\TT)}&\leq \cM,\\
   \sup_{k\geq0}\|u_t^k\|_{L^\infty(\TT)}&\leq \cB.
  \end{aligned}
 \]
 The second spatial and first time derivatives are weak derivatives.

 \item There exists $C = C(T, \mu, \cL,\cM) >0$, independent of $k$, such that for every $k\geq1$,
 \begin{equation}\label{thm eqn consec error convergence}
  \|u^{k+1}-u^k\|_{X_T}\leq C\,2^{-k}.
 \end{equation}
 For example, $C = 2e^{\mu T}\cL(2\cM T + 1)$ is such a constant. 

 \item The sequence $\{u^k\}$ is Cauchy in $X_T$ and converges to
 the unique viscosity solution $u$ of \eqref{cauchy}. Moreover, $u$ inherits the same estimates $\|u_{xx}\|_{L^\infty(\TT)}\leq \cM$ and $\norm{u_t}_{\Li(\TT)}\le \cB$. Lastly, with $C= C(T, \mu, \cL,\cM)>0$ larger if necessary, we have for every $k\geq1$,
 \begin{equation}\label{main:true-error}
  \|u^{k+1}-u\|_{X_T}\leq C \,2^{-k}.
 \end{equation}
 Again, $C = 2e^{\mu T}\cL(2\cM T + 1)$ is such an example.
\end{enumerate}
\end{thm}

Proposition \ref{prop: regularity} establishes part (i). The consecutive
error estimates in Section \ref{sec:convergence} give part (ii), and
summation of these estimates and viscosity stability give part (iii).


\subsection{Motivations}
For the periodic forced graph mean curvature equation, Cesaroni and Novaga \cite[Theorem 2.3]{CN13} established well-posedness and positive-time classical regularity for Lipschitz initial data and forcing. In one space dimension, Cesaroni, Novaga, and Valdinoci \cite[Theorems 2.23 and 2.25]{CNV11} obtained short-time bounds on the second spatial derivative and the time derivative up to the initial time for $W^{2,\infty}$ initial data and bounded forcing. Our contribution is to prove, for $C^{1,1}$ initial data and Lipschitz forcing, corresponding bounds that hold uniformly over all frozen-diffusion iterates on every prescribed finite interval $[0,T]$. These bounds yield geometric convergence in $C([0,T];C^1(\mathbb T))$ and, by passage to the limit, give an alternative proof of the boundedness of $u_{xx}$ and $u_t$ on $\mathbb T\times(0,T)$.

Rather than studying the quasilinear parabolic equation directly, we take inspiration from policy iteration methods of solving nonlinear problems. Though our geometric-type equation does not have any optimization of controls, we follow the natural approach of choosing an initial guess or policy, regardless of its optimality or solvability of the original equation. In standard policy iterative schemes for Hamilton-Jacobi equations, a policy is chosen in the first step of the algorithm, then the policy is evaluated by solving the linearized problem with the chosen policy, then the policy is improved via some optimization using the solution of the preceding linear problem. We relate our frozen-diffusion method to the policy iteration algorithm by thinking of the initial guess of a solution as a first chosen policy, then the act of solving the successive semilinear problem as selecting a next policy. The error bounds for the policies or iterates will improve at each iteration step, which can be seen by \eqref{main:true-error} in Theorem \ref{thm main}. 

Though our convergent iterative approximations are continuous and do not apply directly to numerical methods, such as monotone finite difference methods \cite{mono}, they provide a theoretical foundation for those wanting to employ such an approximation scheme for solving a forced graph mean curvature equation in 1D. Our results provide a rate of convergence and a stopping criterion for the continuous iterative approximations. 

Tang, Tran, and Zhang \cite{TTZ25} establish exponential convergence for policy iteration in semidiscrete and fully discrete approximations of deterministic control problems. Guo, Tran, and Zhang \cite{PI nonconvex} analyze nonconvex viscous Hamilton--Jacobi equations with uncontrolled diffusion. PI methods were studied for exploratory Hamilton-Jacobi equations in \cite{TWZ25}. Exponential convergence and stability under approximate policy evaluation are also studied by Kerimkulov, \v{S}i\v{s}ka, and Szpruch \cite{KSS20}. In our chosen iteration, the diffusion coefficient changes with the previous spatial gradient, whereas the nonlinear first-order term remains implicit.


Graph mean curvature flow has a classical foundation in Ecker and Huisken \cite{EH89}. For spatially periodic forcing independent of the graph-height variable, Cesaroni and Novaga \cite{CN13} study long-time behavior and traveling waves. 

Related forced mean curvature flow problems arise in crystal growth and combustion models: Chen--Giga--Goto \cite{well-posedness}, Evans--Spruck \cite{EvansSpruck1, EvansSpruck2, EvansSpruck3, EvansSpruck4}, Giga-Liu \cite{Giga-Liu2026}, Giga--Mitake--Tran \cite{GMT-SIMA}, Ronney--Xin--Yu \cite{game theory}, Mitake--Mooney--Tran--Xin--Yu \cite{bifurcations}, and Calderon \cite{ADC}. 

The goal of this work is to develop the framework for frozen-diffusion iterative schemes for solving such geometric-type equations as well as provide some well-posedness and regularity results.

\section{Well-posedness and uniform regularity of viscosity iterates}

We construct the iterates and prove their uniform estimates first for smooth data, using comparison and the ordinary maximum principle with doubled spatial variables. Then we apply these results to our original problem with mollified data. These estimates will remain uniform in the mollifying parameter. Thus, by compactness and viscosity stability we have the iterates for the original data; see \cite[Section 6]{user} and \cite{tran}. The convergence arguments in Section \ref{sec:convergence} use the resulting uniform constants. 

\begin{prop}
\label{prop: regularity}
Let $T>0$. For $k\geq0$, let $u^{k+1}$ recursively solve \eqref{iter}. Then, this defines a unique sequence of viscosity solutions that belong to $X_T$. Furthermore, there are $\alpha\in(0,1)$ and finite constants $\cH,\cM,\cB$, independent of $k$,
such that
\begin{align}
 \sup_{k\geq0}\,[u_x^k]_{\al}&\leq \cH,\label{uc:holder}\\
 \sup_{k\geq0}\|u_{xx}^k\|_{\Li(\TT)}&\leq \cM,
       \label{uc:hessian}\\
 \sup_{k\geq0}\|u_t^k\|_{\Li(\TT)}&\leq \cB.
       \label{uc:time}
\end{align}
Here the constants depend only on $T$, $\norm{g_x}_{\Li(\T)}$,
$\|g_{xx}\|_{\Li(\T)}$, $\norm{c}_{\Li(\T)}$, and \newline $\norm{c_x}_{\Li(\T)}$. Also, $[f]_\al:  =\sup_{t\in[0,T]} \sup_{x\neq y} \left\{ \frac{\abs{f(x,t) - f(y,t)}}{\abs{x - y}^\al}\right\}$ is the $\al$-Hölder semi-norm with respect to the spatial variable.
\end{prop}

We first prove uniform-in-$k$ Lipschitz estimate on the smooth iterates. The key is that the estimate need not depend on any higher regularity of data than will be attainable in some sense by our target viscosity regularity class. As a consequence of the uniform bound on the gradient, we have established uniform ellipticity. Note that for each iterate equation, this gives the same ellipticity constant. This allows us to use the scalar divergence-form De Giorgi--Nash--Moser theory on the differentiated equation, which will provide a common gradient modulus of continuity (Hölder modulus). Then we can upgrade this to Lipschitz continuity and establish the uniform-in-$k$ Hessian bound via a standard doubling variables argument. Lastly, we pass all these estimates to our mollified data and use stability of viscosity solutions. For background on modulus-of-continuity methods, see
\cite{AC09a,AC09b,vis bernstein}. 
\bigskip

\begin{proof}
We begin the proof by assuming $g,c$ smooth. Let $U^0 = g$. Note that classical semilinear parabolic theory constructs the next smooth solution. Let $\{U^k\}_{k\ge0}$ denote this sequence of smooth iterates. Moreover, for fixed $k\ge0$ denote $U  = U^{k+1}$ for simplicity of notation. Then we have that $U$ solves the equation 
\begin{equation*} 
U_t - AU_{xx} + c(x) \sqrt{1+U_x^2} =0
\end{equation*}
with initial data $U(x,0) = g(x)$. Here $A: = a(U^k_x)\in(0,1]$. 

Using barrier arguments, we can establish uniform bounds on $U$ and $U_x$. To that end, consider
\[
 U_-(x,t)=-\|g\|_\infty-\|c\|_\infty t,\qquad
 U_+(x,t)=\|g\|_\infty+\|c\|_\infty t.
\]
Clearly, by simple calculation $U_-,U_+$ serve as a subsolution and supersolution, respectively. Then, the comparison principle gives
\begin{equation}\label{eq: smooth-value}
 |U(x,t)|\leq\|g\|_\infty+\|c\|_\infty t,
 \qquad x\in\T,\quad 0\leq t\leq T.
\end{equation}
Observe that the right side is independent of $k$ and also bounds $U^0=g$.

We now bound $U_x$. Consider the function $L(t)=\sinh\left(\operatorname{arcsinh}\|g_x\|_\infty +\|c_x\|_\infty t\right)$ 
which solves
\begin{equation}\label{ell ode}
 L'(t)
   =\|c_x\|_\infty\sqrt{1+L(t)^2},
 \qquad L(0)=\norm{g_x}_{\Li(\T)}.
\end{equation}
We claim that
\[
 \abs{U(x,t)-U(y,t)}\leq L(t)\abs{x - y}.
\]
Indeed, consider the differentiated equation with $P = U_x$ and $P^k = U^k_x$
\begin{equation} \label{eq: differentiated iterate eqn}
    P_t - AP_{xx} - (A_x  - ch'(P))P_x + c_xh(P) = 0, \quad P(x,0) = g_x(x).
\end{equation}
Recall our notation $h(\cdot) = \sqrt{1+(\cdot)^2}$. Then, define the barriers 
\[
P_-(x,t) = -L(t), \quad P_+(x,t) = L(t).
\]
We have that $P_-(x,0) = -\norm{g_x}_{\Li(\T)}\le g_x(x) \le \norm{g_x}_{\Li(\T)} = P_+(x,0)$. Moreover, plugging $P_-$ into the operator in \eqref{eq: differentiated iterate eqn} above along with \eqref{ell ode} gives
\[
-L'(t) + c_x(x)\sqrt{1+(-L(t))^2} \le 0.
\] 
We get the reverse inequality with $P_+$, and so we conclude with the comparison principle that 
\[
\abs{P(x,t)} \le L(t).
\]
Since $L(t)$ is an increasing function we have 
\begin{equation} \label{eq: smooth-lipschitz}
\norm{P}_{\Li(\TT)} = \norm{U_x}_{\Li(\TT)}\le L(T). 
\end{equation}
Observe that this holds for all $k\in\N$. It follows then that 
\[
0<\frac{1}{1+(L(T))^2} \le A \le 1
\]
for all $k\in\N$. From now on denote 
\[
\cL: = L(T) = \sinh\left(\operatorname{arcsinh}\|g_x\|_\infty +\|c_x\|_\infty T\right), \quad \lambda: = \frac{1}{1+\cL^2}.
\]

Now that we have uniform ellipticity with common ellipticity constant for all iterates, we can establish a common Hölder estimate for $U^k_x$. We will again look at the differentiated equation, though we will not distribute the derivative as in \eqref{eq: differentiated iterate eqn} to have the divergence-form equation
\begin{equation} \label{uc:divergence}
    P_t - \partial_x\left(A P_x\right) = \partial _x F,
\end{equation}
where $F: = -c(x)\sqrt{1+ P^2}$.

The scalar inhomogeneous
parabolic De Giorgi--Nash--Moser estimate applies with merely measurable $A$ and bounded flux $F$; see \cite[Theorem C, p. 616 ]{uc:Aronson68} and \cite{uc:AronsonSerrin67}. This is an interior Hölder regularity result, and so we need to ensure that the initial time is included. One standard way is to extend the time domain to include $t=0$. Extending to $-1<t<0$ will suffice. To that end, consider for all such $t\in(-1,0)$
\[
 \widetilde P(x,t)=g_x(x),\qquad
 \widetilde A(x,t)=1,\qquad
 \widetilde F(x,t)=-g_{xx}(x).
\] 
At negative times, $\widetilde A\widetilde P_x+\widetilde F=0$ and $\widetilde P_t = 0$. The traces of $\widetilde P$ at $t=0$ agree, so its distributional time derivative has no jump measure. Thus on $\T\times(-1,T)$, we have
\[
 \widetilde P_t
   =\partial_x(\widetilde A\widetilde P_x+\widetilde F),
 \qquad \lambda\leq\widetilde A\leq1,\qquad
 |\widetilde F|\leq
 \max\{G,\|c\|_\infty\sqrt{1+\cL^2}\}.
\]

Now we can apply the interior estimates which will include $t=0$. 

We obtain some $\alpha\in(0,1)$ and $\cH<\infty$, common to every step $k\ge1$, such that
\begin{equation}\label{double:preliminary-holder}
 [U^k_x]_{\al}\leq \cH.
\end{equation}
At time $T$, the estimate follows by continuity from below. To include the initial step $U^0_x = g_x$, we observe that $g_x$ is already Lipschitz continuous on a compact set and so we have that it is $\al$-Hölder continuous. Therefore, we can increase $\cH$ if necessary to include $U^0_x=g_x$. We conclude that there is a common $\cH$ such that for all $k\in\N$
\begin{equation}\label{double:spatial-modulus}
 |U^k_x(x,t)-U^k_x(y,t)|\leq \cH \abs{x-y}^\alpha.
\end{equation}
This proves \eqref{uc:holder} for the smooth iterates. 

Let us now prove uniform-in-$k$ Hessian bound by the doubling variables. We will use a similar parabola as in Section \ref{sec:gradient-contraction}, with slope $\cM$ and curvature $\kappa$, which are to be defined. We will choose the curvature to absorb the diffusion and forcing terms. To that end, set 
\begin{equation} \label{eq: prop kappa choice}
 \kappa=C_0\cM^2,\qquad C_0 = \frac{(1 + \norm{c}_{\Li(\T)}) + \norm{c_x}_{\Li(\T)}\sqrt{1+ \cL^2}}{2\lambda}.
\end{equation}
Here $\cM$ is chosen, independently of $k$, as 
\begin{equation} \label{eq: choice of M}
 \cM = \max\left\{1 + \frac2{C_0},  \,2\norm{g_{xx}}_{\Li(\T)}, \,(2\cH C_0^{1-\alpha})^{1/\al}\right\}.
\end{equation}
This particular choice will close our induction argument. 

Consider the concave parabola
\begin{equation}\label{double:parabola}
 \phi(r)=\cM r-\frac{\kappa}{2}r^2.
\end{equation}
Observe the maximum of the parabola occurs at $R: =\frac{\cM}{\kappa}$ with value $\phi(R) = \frac{\cM^2}{2\kappa}$. Moreover, by our choice of $\kappa, \cM$ \eqref{eq: prop kappa choice}--\eqref{eq: choice of M}, we have that 
\[
R = \frac \cM\kappa = \frac 1{C_0\cM} \le\frac{1}{C_0(\frac2{C_0} + 1)} < \frac12.
\]
For radii $0\le r \le R$, we have 
\begin{equation} \label{eq: properties of parabola small r}
 \frac{\cM r}{2}\leq\phi(r)\leq \cM r,\quad
 0\leq\phi'(r)\leq \cM,\quad \phi''(r)=-\kappa.
\end{equation}
It is important that the parabola has a non-negative slope and linear lower bound in this particular region. 

We prove this uniform-in-$k$ Hessian bound via an inductive argument. Let us consider the base case. Recall that $P^0_x = U^0_{xx} = g_{xx}$ and that $\norm{g_{xx}}_{\Li(\T)}\le \cM$ given our choice of $\cM$ \eqref{eq: choice of M}. Now we suppose for our induction hypothesis that 
\begin{equation} \label{eq: induction hypothesis}
\norm{P^k_x}_{\Li(\TT)} \le \cM,
\end{equation}
Now we aim to prove $\norm{P_x}_{\Li(\TT)} \le \cM$. It will suffice to prove the Lipschitz property of $P$ for all $x,y\in\T$ such that 
\begin{equation*} 
\abs{x - y} = d_\T(x,y) \le R.
\end{equation*}
In other words, for $x,y\in\T$ satisfying the radius condition above we will show
\begin{equation*} \label{eq: Lip estimate for grad on small radii}
    \abs{P(x,t) - P(y,t)} \le \cM \abs{x-y}, 
\end{equation*}
Rewrite \eqref{eq: differentiated iterate eqn} into nondivergence form 
\begin{equation} \label{eq: non div form diff pde}
    P_t - A P_{xx} - b P_x = f, \quad P(x,0) = g_x(x)
\end{equation}
where we denote $A = a(P^k)$, $b = A_x - c(x) h'(P)$, and $f = -c_x(x) h(P)$. By \eqref{eq: smooth-lipschitz} and \eqref{eq: induction hypothesis}, we have 
\begin{equation}\label{double:drift-bounds}
 \lambda\leq A\leq1,\qquad |b|\leq \cM+ \norm{c}_{\Li(\T)},\qquad |f|\leq \norm{c_x}_{\Li(\T)}\sqrt{1+ \cL^2}.
\end{equation}
Let us suppose for contradiction that 
\begin{equation*}
    \max_{\abs{x-y}\le R,t} \left\{ P(x,t) - P(y,t) - \phi(|x-y|) \right\} >0.
\end{equation*}
Consider the auxiliary function 
\[
\Psi(x,y,t):=P(x,t)-P(y,t)-\phi(\abs{x-y}) -\frac{\eta}{T-t}.
\]
Then by continuity, we have for $\eta>0$ sufficiently small that 
\begin{equation} \label{eq: aux pos max for lip of grad}
 \max_{\abs{x-y}\le R,t}\Psi(x,y,t)>0.
\end{equation}
Let $(x_0,y_0,t_0)$ denote the maximizer of $\Psi$. We have that $t_0 \ne 0$. If this were not the case, then we would have 
\begin{align*}
    \Psi(x_0,y_0,0) &= g_x(x_0) - g_x(y_0) - \phi(|x_0 - y_0|) - \frac{\eta}{T} \\
    & \le \norm{g_{xx}}_{\Li(\T)}|x_0 - y_0| - \phi(|x_0 - y_0|) - \frac{\eta}{T} \\
    & \le \norm{g_{xx}}_{\Li(\T)}|x_0 - y_0| - \frac{\cM}2|x_0 - y_0| - \frac{\eta}{T} \\
    & \le - \frac \eta T <0,
\end{align*}
which contradicts \eqref{eq: aux pos max for lip of grad}. Note that we used \eqref{eq: properties of parabola small r} and \eqref{eq: choice of M} to get the last two inequalities. Hence, $t_0 \ne 0$. Of course we have that $r_0 : = \abs{x_0 - y_0} \le R$. Clearly, $r_0 \ne 0$, as it contradicts \eqref{eq: aux pos max for lip of grad}. We now show that $r_0<R$ must be true. Suppose not and let $r_0 = R$. Then we have 
\begin{align*}
    \Psi(x_0,y_0,t_0) &= P(x_0,t_0) - P(y_0,t_0) - \phi (R) - \frac{\eta}{T-t_0} \\
    & \le \cH R^\al - \frac{\cM^2}{2\kappa} - \frac{\eta}{T-t_0} \\
    & = \cH \frac{\cM^\al}{\kappa^\al} - \frac{\cM^2}{2\kappa} - \frac{\eta}{T-t_0}.
\end{align*}
where we used the Hölder continuity of $P$ from \eqref{uc:holder} and the fact that $R = \frac \cM\kappa$. We claim that 
\[
2\cH \kappa^{1-\al} \le \cM^{2-\al}, 
\]
which will yield the contradiction. Recall our choice of the curvature $\kappa$ \eqref{eq: prop kappa choice}. Hence we have 
\[
2\cH \kappa^{1-\al} = 2\cH C_0^{1-\al} \cM^{2-2\al} = \frac{2\cH C_0^{1-\al}}{\cM^\al} \cM^{2-\al} \le \cM^{2-\al},
\]
where we used \eqref{eq: choice of M}. Thus, we have that $\Psi(x_0,y_0,t_0) \le -\frac{\eta}{T-t_0}<0$, which is a contradiction to \eqref{eq: aux pos max for lip of grad}. We conclude that $r_0 \in(0,R)$. 

Let us apply the calculus maximum principle to the auxiliary function $\Psi$ at its maximizer $(x_0,y_0,t_0)$. Since $P$ is smooth, the first spatial derivatives give
\[
 P_x(x_0,t_0)=P_x(y_0,t_0)
   =Q:=\frac{(x_0-y_0)}{\abs{x_0 - y_0}}\phi'(r_0),
\]
with $|Q| \le \cM$ using the slope property of the parabola \eqref{eq: properties of parabola small r}. Meanwhile, the time derivative gives
\[
 P_t(x_0,t_0)-P_t(y_0,t_0)=\frac{\eta}{(T-t_0)^2}.
\]
The second-order condition $D^2_{x,y}\Psi(x_0,y_0,t_0)\leq0$ reads
\begin{equation}\label{double:matrix}
 \begin{pmatrix}
 P_{xx}(x_0,t_0)&0\\0&-P_{xx}(y_0,t_0)
 \end{pmatrix}
 \leq-\kappa\begin{pmatrix}1&-1\\-1&1\end{pmatrix}.
\end{equation}
Write $A_1=A(x_0,t_0)$ and $A_2=A(y_0,t_0)$.
Test \eqref{double:matrix} against the vector \newline
$(\sqrt{A_1},-\sqrt{A_2})^T$ to obtain
\begin{align*}
 A_1P_{xx}(x_0,t_0)-A_2P_{xx}(y_0,t_0)
 &\leq-\kappa(\sqrt{A_1}+\sqrt{A_2})^2\\
 &\leq-4\lambda\kappa.
\end{align*}
We used the ellipticity constant bounds here. Subtracting the equations \eqref{eq: non div form diff pde} for $P(x_0,t_0)$ and $P(y_0,t_0)$ and using the maximum principle identities give 
\begin{align*}
 \frac{\eta}{(T-t_0)^2}
 &=A_1P_{xx}(x_0,t_0)-A_2P_{xx}(y_0,t_0)\\
 &\quad+[b(x_0,t_0)-b(y_0,t_0)]Q+f(x_0,t_0)-f(y_0,t_0)\\
 &\leq-4\lambda\kappa
    +2(\cM+\norm{c}_{\Li(\T)})\cM+2\norm{c_x}_{\Li(\T)}\sqrt{1+ \cL^2}\\
 & \le -4\lambda C_0\cM^2 + 2\left[(1+\norm{c}_{\Li(\T)}) + \norm{c_x}_{\Li(\T)}\sqrt{1+ \cL^2} \right]\cM^2 = 0. 
\end{align*}
Note that we used bounds \eqref{double:drift-bounds} above and the fact that $\cM\ge1$ \eqref{eq: choice of M}. This is absurd and so we must have $\Psi\leq0$ for all $x,y\in\T$ such that $\abs{x - y} \le R$. Letting $\eta\to0^+$, interchanging
$x$ and $y$, and using continuity at $T$ gives for all $t\in[0,T]$
\[
 |P(x,t)-P(y,t)|\leq\phi(\abs{x-y})\leq \cM \abs{x-y}
 \quad\text{if } \abs{x-y}\leq R.
\]
For arbitrary $x,y\in\T$, choose a partition $x_0,\ldots,x_N$ of a shortest arc from $x$ to $y$, with $x_0=x$, $x_N=y$, and successive distances at most $R$. Applying the previous estimate to each pair gives
\[
 |P(x,t)-P(y,t)|
 \leq \cM\sum_{j=1}^N |x_j - x_{j-1}|=\cM |x-y|.
\]
Thus, the Lipschitz bound holds for every pair with the same constant. Thus, we have $\norm{P_x}_{\Li(\TT)}\leq \cM$, and the induction is closed with the same $R,\cM$ at every step. We have proved \eqref{uc:hessian}, and the equation gives
\begin{equation}\label{double:time-bound}
 \|U^{k}_t\|_\infty\leq
 \cB:=\cM+\|c\|_{\Li(\T)}\sqrt{1+\cL^2},\qquad k\geq0.
\end{equation}
Note for $k=0$ the time derivative is zero.

We have proven our desired result for smooth data. Now we will show this holds for our rougher data as in Assumption \ref{ass1}. Take a standard periodic mollification and denote the mollified data: $g^\delta,c^\delta$. Observe that the bounds on $\|g\|_{C^{1,1}(\T)}$ and $\|c\|_{C^{0,1}(\T)}$ are preserved throughout. Thus, all bounds and estimates attained for the smooth sequence of solutions $\{u^{k,\del}\}_{k\ge1}$ are uniform in the mollifying parameter $\del>0$ as well as iteration step $k\ge 1$. By the estimates uniform-in-$\del$ and the Arzelà–Ascoli theorem, for each fixed $k$ we have 
\[
 u^{k,\delta}\longrightarrow u^k,\qquad
 u_x^{k,\delta}\longrightarrow p^k
 \quad\text{uniformly on }\T\times[0,T].
\]
Moreover, we have that $p^k=u_x^k$ by integrating in space. In particular,
$u^k\in C([0,T];C^1(\T))$. Uniform convergence preserves both the value estimate \eqref{eq: smooth-value} and the global spatial Lipschitz estimate \eqref{eq: smooth-lipschitz}. Furthermore, by passing to the limit in the spatial Lipschitz bound for $u_x^{k,\delta}$ and the temporal Lipschitz bound for $u^{k,\delta}$ gives $\norm{u_{xx}^k}_{\Li(\TT)}\leq \cM$ and $\norm{u_t^k}_{\Li(\TT)}\leq \cB$ for each fixed $k$. The frozen coefficients converge uniformly, so viscosity stability passes each equation to the limit. The initial data converge in $C^1$, so the initial condition is retained. Lastly, the usual parabolic viscosity comparison principle gives uniqueness for each frozen equation, and the constructed sequence is independent of the chosen subsequence. 
\end{proof}

\begin{rem}
We have seen that once the family $\{u^k_x\}_{k\in\N}$ has a common spatial Hölder continuity, we are able to upgrade the regularity immediately to Lipschitz. 
\end{rem}

\begin{rem}
The parabola \eqref{double:parabola} is exactly of the same form as the increasing portion of the cutoff parabola in Section \ref{sec:gradient-contraction}. For the consecutive error, a preceding value estimate controls the entire flat part of the cutoff. Here the common gradient modulus controls the boundary $r=R$, so we apply the maximum principle on the strip $0\leq r\leq R$. Extending $\phi$ by the constant $\cM^2/(2\kappa)$ for $r>R$ would not automatically exclude a positive maximum at larger distances: the bound $
\cH R^\alpha$ only controls pairs at distance $R$.  
\end{rem}

Let us now turn to the convergence of our iterative scheme and study the consecutive iterate error.

\section{Convergence of frozen-diffusion iteration} \label{sec:convergence}

\subsection{Consecutive policy error}

In this section, we focus on the error between successive iterates. Fix $k\ge1$ and define $v^{k}: = u^{k} - u^{k-1}$. By subtracting the two equations for $u^{k+1}$ and $u^k$ with $k\ge1$, we get a formal equation for $v^{k+1}$
\begin{equation} \tag{D$_k$} \label{eq: consec error}
    \left\{
    \begin{aligned}
        &v^{k+1}_t - a(u^k_x)v^{k+1}_{xx} + c(x) \Theta_h(u^{k+1}_x,u^k_x)v^{k+1}_x = u^k_{xx}\Theta_a(u^k_x,u^{k-1}_x)v^k_x && \text{in } \TT \\
        &v^{k+1}(x,0) = 0 && \text{on } \T,
    \end{aligned}
    \right.
\end{equation}
where 
\[
\Theta_h(p,q): = \int_0^1 h^\prime((1-s)q +sp) \,ds
\]
and 
\[
\Theta_a(p,q): = \int_0^1 a^\prime((1-s)q + sp)\,ds.
\]
It is clear that $|\Theta_h(p,q)| \le 1$ and $|\Theta_a(p,q)| \le1$.

Observe that though we have the regularity from Proposition \ref{prop: regularity}, the right hand side of \eqref{eq: consec error} is bounded measurable. We thus apply the doubling variables technique to $u^{k+1}$ and $u^k$ as opposed to $v^{k+1}$ directly.  

\begin{lem}[Consecutive value estimates]\label{bound for consec error}
Let $\{u^k\}_{k\ge1}$ be the sequence of viscosity policies solving \eqref{iter}
with the bound in Proposition \ref{prop: regularity}, and set
$v^{k+1}=u^{k+1}-u^{k}$ for $k\in\N$. For every $k\geq1$ and $t\in[0,T]$,
\begin{equation}\label{consec:integral-value}
 \|v^{k+1}(\cdot,t)\|_{L^\infty(\T)}
 \leq \cM\int_0^t\|v_x^k(\cdot,s)\|_{L^\infty(\T)}\,ds.
\end{equation}
Consequently,
\begin{equation}\label{bound for v}
 \|v^{k+1}\|_{L^\infty(\TT)}
 \leq \cM T\|v_x^k\|_{L^\infty(\TT)}.
\end{equation}
For every $\mu>0$, we also have
\begin{equation}\label{consec error bound to exp}
 \|v^{k+1}(\cdot,t)\|_{L^\infty(\T)}
 \leq\frac{\cM}{\mu}e^{\mu t}\|v_x^k\|_\mu,
\end{equation}
and hence
\begin{equation}\label{bound for v to mu}
 \|v^{k+1}\|_\mu\leq\frac{\cM}{\mu}\|v_x^k\|_\mu.
\end{equation}
\end{lem}

\begin{proof}
We will use the standard doubling variables method again. We begin by supposing for contradiction that 
\[
\max_{(x,t)\in\T\times[0,T]}\left\{ u^{k+1}(x,t) - u^k(x,t) - \cM\int_0^t \norm{v^k_x(\cdot,s)}_{\Li(\T)}\,ds \right\} >0.
\]
Denote $M(t): = \cM\int_0^t\norm{v^k_x(\cdot,s)}_{\Li(\T)}\,ds$. Let us double the variables and consider the following auxiliary function:
\[
\Psi^\ep (x,y,t): = u^{k+1}(x,t) - u^k(y,t) - \frac{\abs{x-y}^2}{2\ep} - M(t) - \frac{\eta}{T- t}.
\]
Note that by continuity, for $\eta>0$ and $\ep>0$ sufficiently small we have that 
\begin{equation} \label{pos aux2}
    \max_{(x,y,t)\in\T^2\times[0,T)}\Psi^\ep(x,y,t) = \Psi^\ep(x_\ep,y_\ep, t_\ep) >0. 
\end{equation}
The maximum goes to $-\infty$ as $t\to T$. Let us define $\rep = |\xep - \yep|$. Note that $t_\ep \neq0$. Indeed if $\tep=0$, then we have
\[
\Psi^\ep(\xep,\yep,0)  = g(\xep) - g(\yep) - \frac{\abs{\xep - \yep}^2}{2\ep} - M(0) - \frac\eta T.
\]
Using the Lipschitz property of the initial data we have 
\[
\Psi^\ep(\xep,\yep,0)  \le \norm{g_x}_{\Li(\T)} \rep - \frac 1{2\ep}\rep^2 - \frac\eta T.
\]
Thus, for fixed $\eta>0$, we can choose to work with $\ep>0$ sufficiently small so that $s\mapsto \norm{g_x}_{\Li(\T)} s - \frac 1{2\ep}s^2 - \frac\eta T$ is nonpositive, thus deriving a contradiction.

For clarity, we state that we will send the parameters to zero in the following order: $\ep\to0^+$ then $\eta\to0^+$. We have the standard penalization result that 
\begin{equation} \label{doubling}
\abs{x_\ep - \yep} \to 0 \quad \text{as }\ep\to0^+
\end{equation}
up to a subsequence.
Now define the test function
\[
\varphi(x,y,t): = \frac{\abs{x-y}^2}{2\ep} + M(t) + \frac{\eta}{T-t}.
\]
Then, we have 
\begin{itemize}
    \item $D_x\varphi(\xep,\yep,\tep) = \frac{1}{\ep}(\xep - \yep) = -D_y\varphi(\xep,\yep,\tep)$
    \item $D_{xx}\varphi(\xep,\yep,\tep) = \frac{1}{\ep} = D_{yy}\varphi(\xep,\yep,\tep)$
    \item $D_{xy}\varphi(\xep,\yep,\tep) = -\frac{1}{\ep} = D_{yx}\varphi(\xep,\yep,\tep)$
    \item $\varphi_t(\xep,\yep,\tep) = M^\prime(\tep) + \frac{\eta}{(T-\tep)^2}$
\end{itemize}
Now let us apply the Crandall-Ishii lemma \cite{user}. Choose $\kappa>0$ such that
\[
\kappa D^2\varphi(\xep,\yep,\tep) < I.
\] 
Then, there exist $b_1,b_2\in\R$ and $\X,\Y\in\mathbb S^{1\times1}$ so that 

\begin{enumerate}[(i)]
    \item $\begin{pmatrix}
        \X & 0 \\
        0 & -\Y
    \end{pmatrix} \le \frac{1}{\ep} 
    \begin{pmatrix}
        1 & -1 \\
        -1 & 1
    \end{pmatrix} + \frac\kappa{\ep^2}\begin{pmatrix}
        1 & -1 \\
        -1 & 1
    \end{pmatrix}^2$
    \item $\left(b_1,\frac{1}{\ep}(\xep - \yep), \X  \right)\in \psuperjet u^{k+1}(\xep,\tep)$
    \item $\left(b_2,\frac{1}{\ep}(\xep - \yep), \Y  \right)\in \psubjet u^{k}(\yep,\tep)$
    \item $b_1 - b_2 = \varphi_t (\xep,\yep,\tep) = M^\prime(\tep) + \frac{\eta}{(T - \tep)^2}$.
\end{enumerate}
Applying the viscosity subsolution and supersolution tests gives
\[
b_1 - a(u^k_x(\xep,\tep))\X + c(\xep) \sqrt{1+ \left(\frac{1}{\ep}(\xep - \yep)\right)^2} \le 0
\]
and 
\[
b_2 - a(u^{k-1}_x(\yep,\tep))\Y + c(\yep) \sqrt{1+ \left(\frac{1}{\ep}(\xep - \yep)\right)^2} \ge 0.
\]
It follows from combining both inequalities that
\begin{equation}\label{combo}
\begin{aligned} 
M^\prime(\tep) + \frac{\eta}{(T - \tep)^2} \le a(u^k_x(\xep,\tep))\X &- a(u^{k-1}_x(\yep,\tep))\Y \\
&+ [c(\yep) - c(\xep)]\sqrt{1+ \left(\frac{1}{\ep}(\xep - \yep)\right)^2}.
\end{aligned}
\end{equation}

Testing the key inequality from the parabolic Crandall-Ishii lemma against the vector $\xi = (1,1)^T$ we get 
\begin{align} \label{key test}
\xi^T \begin{pmatrix} \X & 0 \\ 0 & -\Y \end{pmatrix} \xi = \X - \Y \le 0 = \frac{1}{\ep}\xi^T \begin{pmatrix} 1 & -1 \\ -1 & 1 \end{pmatrix} \xi + \frac\kappa{\ep^2}\xi^T \begin{pmatrix} 1 & -1 \\ -1 & 1 \end{pmatrix}^2 \xi.
\end{align}
as 
\[
\begin{pmatrix} 1 & -1 \\ -1 & 1 \end{pmatrix} \xi = \vec0.
\]
Let us deal with the diffusion terms on the right hand side of inequality \eqref{combo}. That is, 
\begin{align*}
    a(u^k_x(\xep,\tep))\X - a(u^{k-1}_x(\yep,\tep))\Y &= a(u^k_x(\xep,\tep))[\X - \Y]\\
    &+ [a(u^k_x(\xep,\tep)) - a(u^{k-1}_x(\yep,\tep))]\Y\\
    & \le [a(u^k_x(\xep,\tep)) - a(u^{k-1}_x(\yep,\tep))]\Y
\end{align*}
where we used the fact that $a(\cdot)\ge 0$. Recall the fact that $a(\cdot)$ is also Lipschitz with Lipschitz constant at most 1. Hence, 
\begin{align*}
    \abs{a(u^k_x(\xep,\tep)) - a(u^{k-1}_x(\yep,\tep))} &\le  \abs{a(u^k_x(\xep,\tep)) - a(u^{k-1}_x(\xep,\tep))} \\
    & + \abs{a(u^{k-1}_x(\xep,\tep)) - a(u^{k-1}_x(\yep,\tep))} \\
    & \le \abs{v^k_x(\xep,\tep)} + \norm{u^{k-1}_{xx}}_{\Li(\TT)}\abs{\xep - \yep}\\
    & \le \norm{v^k_x(\cdot,\tep)}_{\Li(\T)} + \cM\abs{\xep - \yep}.
\end{align*}
On the other hand, as we have the uniform-in-$k$ bound $\norm{u^{k}_{xx}}_{\Li(\TT)}\le \cM$, then the generalized Hessian matrix $\Y$ inherits the same upper bound and $\X$ inherits the lower bound $-\cM$. Then \eqref{key test} implies $\abs{\Y}\le \cM$. Thus, the diffusion terms have the estimate 
\[
a(u^k_x(\xep,\tep))\X - a(u^{k-1}_x(\yep,\tep))\Y \le \cM\norm{v^k_x(\cdot,\tep)}_{\Li(\T)} + (\cM)^2\abs{\xep - \yep}. 
\]
Now let us deal with the last term on the right hand side of \eqref{combo}, i.e., 
\begin{align*}
[c(\yep) - c(\xep)]\sqrt{1+ \left(\frac{1}{\ep}(\xep - \yep)\right)^2} &\le \norm{c_x}_{\Li(\T)}\sqrt{1+ \left(\frac{1}{\ep}(\xep - \yep)\right)^2} \abs{\xep - \yep} \\
& \leq h(\cL)\norm{c_x}_{\Li(\T)}\abs{\xep - \yep},
\end{align*}
where we used the uniform-in-$k$ Lipschitz bound on $u^k$ to bound the generalized gradient. In summary, we have 
\begin{align*}
    M^\prime(\tep) + \frac{\eta}{(T - \tep)^2} \le \cM\norm{v^k_x(\cdot,\tep)}_{\Li(\T)} &+ (\cM)^2\abs{\xep - \yep} \\
    &+ h(\cL)\norm{c_x}_{\Li(\T)}\abs{\xep - \yep}
\end{align*}
Recalling that $M^\prime(\tep) = \cM \norm{v^k_x(\cdot,\tep)}_{\Li(\T)}$ and using the crude estimate $\frac{\eta}{(T - \tep)^2} \ge \frac{\eta}{T^2}$, we have
\begin{equation*}
    \frac{\eta}{T^2} \le \left[(\cM)^2 + h(\cL)\norm{c_x}_{\Li(\T)}\right]\abs{\xep - \yep}. 
\end{equation*}
Sending $\ep\to 0^+$ and using the fact \eqref{doubling} gives 
\[
\frac{\eta}{T^2} \le 0,
\]
which is absurd. Thus, 
\[
u^{k+1}(x,t) - u^k(x,t) \le M(t) + \frac{\eta}{T - t}.
\]
This holds for every $\eta>0$ small enough and so we send $\eta\to 0^+$. By continuity, we have the estimate holding for $t = T$. Lastly, by a symmetric argument and swapping roles of the functions we get our desired result.

Taking the supremum in time in \eqref{consec:integral-value} gives
\eqref{bound for v}. To obtain the weighted estimates, use
\eqref{consec:integral-value} and the definition of $\|\cdot\|_\mu$.
    Clearly, it follows that 
    \begin{align*}
        \cM \int_0^t \norm{v^k_x(\cdot,s)}_{\Li(\T)}\, ds &= \cM \int_0^t e^{\mu s} e^{-\mu s}\norm{v^k_x(\cdot,s)}_{\Li(\T)} \,ds \\
        & \leq \cM \norm{v^k_x}_{\mu} \int_0^t e^{\mu s} \,ds = \frac{\cM}{\mu} (e^{\mu t}-1) \norm{v^k_x}_{\mu}\\
        & \le \frac{\cM}{\mu} e^{\mu t} \norm{v^k_x}_{\mu}.
    \end{align*}

This proves \eqref{consec error bound to exp}. Multiplication by
$e^{-\mu t}$ and taking the supremum over $t\in[0,T]$ give
\eqref{bound for v to mu}.
\end{proof}

\subsection{Gradient estimates and contraction}\label{sec:gradient-contraction}

This is where the importance of the parameter $\mu>0$ will come into play. The idea is that the added cost of the exponential on the right hand side will be paid when performing our Lipschitz argument and matching norms. We will now aim to prove a Lipschitz estimate for the current consecutive error $v^{k+1}$ in terms of the gradient of the previous consecutive error $v^k_x$. This is natural as this appears in the forcing term in the formal equation \eqref{eq: consec error}. This will be the source for the geometric convergence. 

It turns out that applying the doubling variables method and Crandall-Ishii lemma against the Lipschitz modulus of continuity will not be enough. In particular, there is no second-order information generated when testing against such a linear object. The next natural idea is to test against a second-order object. However, a general paraboloid will not be sufficient, as the gradient changes sign at the maximum or minimum. To remedy this, we construct a test function that provides negative curvature, enough to absorb some \textit{bad} terms, and positive first-order information. One such example is the following cutoff parabola:

    Define $\Phi: [0,\infty)\times[0,T] \to [0,\infty)$ by 
    \begin{equation*}
        \Phi(r,t): = \norm{v^k_x}_\mu e^{\mu t} \phi(r),
    \end{equation*}
    where 
    \begin{equation*}
        \phi(r): = \left \{
        \begin{aligned}
            &\ell r - \frac{\kappa}{2} r^2 &&\text{ if } r\le r^* ,\\
            & \frac{\ell^2}{2\kappa} &&\text{ if } r > r^*, 
        \end{aligned}
        \right.
    \end{equation*}
    with 
    \begin{equation} \label{eq: cutoff choice of slope}
    \ell = \cM \left( \frac{2}{\lambda \mu} \right)^{1/2}, \quad \kappa = \frac{\cM}{2\lambda}, \quad r^* = \frac{\ell}{\kappa}.
    \end{equation}
Let us discuss the importance of the linear slope $\ell$. As can be seen in the estimate \eqref{pointwise lip for grad consec} of Lemma \ref{lem lip for grad consec}, the factor $\ell$ will be the source of the contraction as long as it is chosen to decay with respect to the discount parameter $\mu$. This is only true after normalizing the exponential factor by matching norms. 

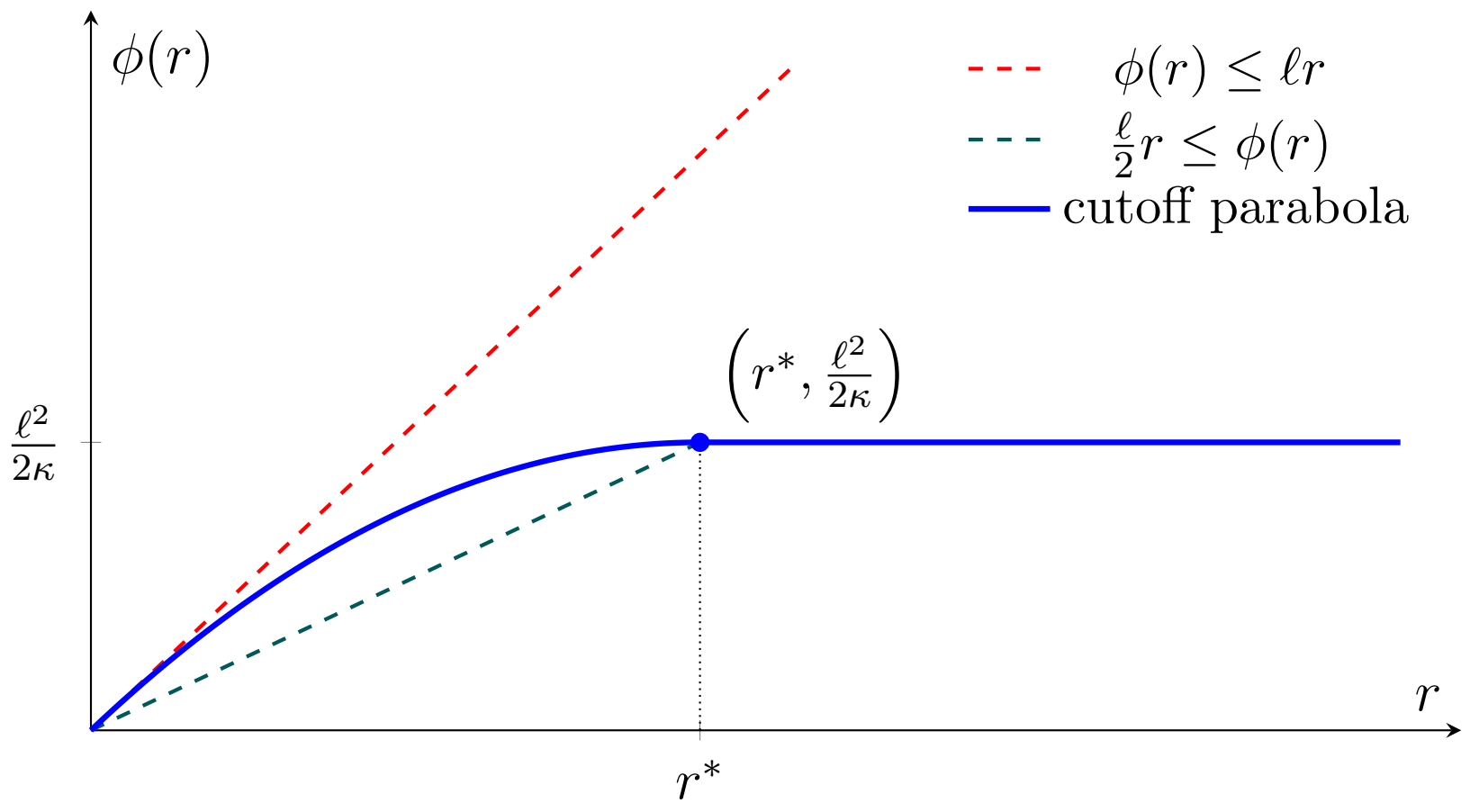
\begin{figure}[ht]
\centering
\begin{tikzpicture}
\begin{axis}[
    width=0.78\textwidth,
    height=0.46\textwidth,
    axis lines=middle,
    xmin=0, xmax=2.25,
    ymin=0, ymax=1.25,
    xlabel={$r$},
    ylabel={$\displaystyle \phi(r)$},
    xtick={1},
    xticklabels={$r^*$},
    ytick={0.5},
    yticklabels={$\frac{\ell^2}{2\kappa}$},
    legend style={
        at={(0.98,0.98)},
        anchor=north east,
        draw=none,
        fill=white,
        font=\small
    },
    samples=200,
    domain=0:1,
    clip=false,
]

\addplot[thick, red, dashed, domain=0:1.15]
    {x};
\addlegendentry{$\phi(r)\leq \ell r$ \;}

\addplot[thick, teal!70!black, dashed, domain=0:1]
    {x/2};
\addlegendentry{$\frac{\ell}{2}r\leq\phi(r)$ \;}

\addplot[very thick, blue]
    {x - x^2/2};
\addlegendentry{cutoff parabola}

\addplot[very thick, blue, domain=1:2.15]
    {1/2};

\addplot[only marks, mark=*, mark size=1.8pt, blue]
    coordinates {(1,0.5)};
\node[above right, font=\small] at (axis cs:1,0.5)
    {$\left(r^\ast,\frac{\ell^2}{2\kappa}\right)$};

\draw[densely dotted] (axis cs:1,0) -- (axis cs:1,0.5);

\end{axis}
\end{tikzpicture}
\caption{The red line is the upper linear bound in \eqref{cutoff parabola upper bound} after factoring out $e^{\mu t}\lVert v_x^k\rVert_\mu$,
and the green line is the lower bound \eqref{cutoff parabola lower bound}.}
\label{fig:cutoff-parabola}
\end{figure}

See Figure \ref{fig:cutoff-parabola} below for a picture of the cutoff parabola. 


Observe that on $0<r<r^*$ the slope is positive and the curvature is constant and negative. For $r> r^*$, the slope and curvature are zero. At $r=r^*$, the slope is zero, but there is a jump discontinuity for the curvature as it goes from $-\kappa$ to zero. Thus we have that the cutoff parabola is not $C^2$ smooth in space exactly at $r = r^*$. This will be remedied by choices of parameters $\ell, \kappa$, which will force the maximizer in our doubling variables argument to only live in the smooth parabolic region. Lastly, observe that 
\begin{equation} \label{cutoff parabola upper bound}
    \Phi(\abs{x-y},t) \le e^{\mu t} \norm{v^k_x}_\mu \ell \abs{x - y}
\end{equation}
for every $(x,y,t)\in\T^2 \times[0,T]$ and 
\begin{equation} \label{cutoff parabola lower bound}
    \frac{\ell}{2}r \le \phi(r) 
\end{equation}
for all $r\in[0,r^*]$.
We will now state the following lemma concerning the Lipschitz estimate for $v^{k+1}$:

\begin{lem} \label{lem lip for grad consec}
    For $\mu$ positive satisfying $\mu  \ge  2\left(\norm{c_x}_{\Li(\T)} + \norm{c}_{\Li(\T)} \cM \right)$ and any $k\in\N$, we have that 
    \begin{equation} \label{pointwise lip for grad consec}
        \abs{v^{k+1}(x,t) - v^{k+1}(y,t)} \le e^{\mu t} \norm{v^k_x}_\mu \ell \abs{x - y}
    \end{equation}
    for all $(x,y,t)\in\T^2 \times[0,T]$. With our choice for $\ell$ \eqref{eq: cutoff choice of slope}, this gives
    \begin{equation} \label{lip bound for grad consec}
    \norm{v^{k+1}_x}_{\Li(\TT)}\le \left(\frac{2}{\lambda \mu} \right)^{1/2}\cM e^{\mu T} \norm{v^k_x}_\mu.
    \end{equation}
\end{lem}

\begin{proof}
    For the case when $\norm{v^k_x}_\mu = 0$, we know by \eqref{consec error bound to exp} that $v^{k+1}\equiv0$. Thus, \eqref{pointwise lip for grad consec} holds trivially. So, we will assume without loss of generality that $\norm{v^k_x}_\mu \neq 0$. We will prove our desired result by first proving the sharper estimate:
    \[
    \abs{v^{k+1}(x,t) - v^{k+1}(y,t)} \le \Phi(|x-y|,t)
    \]
    for all $(x,y,t)\in\T^2 \times[0,T]$.

    Note that as our sequence of policies $\{u^k\}_{k\in\N}\subset \ccone$ with $\{u^k_{xx}\}_{k\in\N}\subset \Li(\TT)$, 
    the available regularity does not justify applying viscosity tests directly to the difference \(v^{k+1}\) in \eqref{eq: consec error}. The remedy is to double the variables and consider $u^{k+1}$ and $u^k$ separately. To that end, let us prove that 
    \[
    u^{k+1}(x,t) - u^k(x,t) - u^{k+1}(y,t) + u^k(y,t) \le \Phi(|x-y|,t)
    \]
    holds true. Suppose for contradiction that 
    \[
    \max_{(x,y,t)}\left\{ u^{k+1}(x,t) - u^k(x,t) - u^{k+1}(y,t) + u^k(y,t) - \Phi(|x-y|,t) \right\} >0.
    \]
    Next we consider the perturbation 
    \[
    \Psi^0(x,y,t): = u^{k+1}(x,t) - u^k(x,t) - u^{k+1}(y,t) + u^k(y,t) - \Phi(|x-y|,t)  - \frac{\eta}{T - t}.
    \]
    By continuity, for $\eta>0$ sufficiently small we have 
    \begin{equation} \label{pos aux before 4 variables}
    \max_{(x,y,t)} \Psi^0(x,y,t) = \Psi^0(x^0, y^0, t^0)>0,
    \end{equation}
    where $(x^0, y^0, t^0)\in \T^2 \times [0,T)$ is such a maximizer. As before, we will state some facts about the maximizer. 
    
    We have $x^0 \neq y^0$. If not, then we get the inequality 
    \[
    \Psi^0(x^0,y^0,t^0) = \Psi^0(x^0,x^0,t^0) = -\frac{\eta}{T - t^0} <0
    \]
    contradicting \eqref{pos aux before 4 variables}.
    
    We have that $t^0 \neq 0$. If $t^0=  0$, then 
    \[
    \Psi^0(x^0,y^0,t^0) = \Psi^0(x^0,y^0,0) = -\Phi(|x^0 - y^0|,0) - \frac{\eta}{T} <0,
    \]
    which again contradicts \eqref{pos aux before 4 variables}.
    
    Lastly, we have $r^0: = |x^0 - y^0|< r^*$, i.e., $r^0$ is found before the cutoff. Suppose not. Then, $\phi(r^0) = \frac{\ell^2}{2\kappa}$. Moreover, we have that 
    \begin{align*}
    \Psi^0(x^0,y^0,t^0) &= u^{k+1}(x^0,t^0) - u^k(x^0,t^0) - u^{k+1}(y^0,t^0) + u^k(y^0,t^0) \\
   & - \norm{v^k_x}_\mu e^{\mu t^0} \frac{\ell^2}{2\kappa} - \frac{\eta}{T - t^0}\\
    & = v^{k+1} (x^0,t^0) - v^{k+1}(y^0,t^0) - \norm{v^k_x}_\mu e^{\mu t^0} \frac{\ell^2}{2\kappa} - \frac{\eta}{T - t^0} \\
    & \le 2\norm{v^{k+1}(\cdot,t^0)}_{\Li(\T)} - \norm{v^k_x}_\mu e^{\mu t^0} \frac{\ell^2}{2\kappa} - \frac{\eta}{T - t^0}  \\
    & \le \left(\frac{2\cM}{\mu} - \frac{\ell^2}{2\kappa} \right)e^{\mu t^0}{\mu} \norm{v^k_x}_\mu - \frac{\eta}{T - t^0},
    \end{align*}
    where we used \eqref{consec error bound to exp} to get the last inequality. Recalling our choices for slope $\ell$ and curvature $\kappa$ \eqref{eq: cutoff choice of slope}, we indeed have 
    \[
    \frac{2\cM}{\mu} - \frac{\ell^2}{2\kappa} = 0
    \]
    and so
    \begin{align*}
        \Psi^0(x^0,y^0,t^0) & \le - \frac{\eta}{T - t^0} <0,
    \end{align*}
which contradicts \eqref{pos aux before 4 variables}.

This will allow us to perform any viscosity subsolution and supersolution tests safely. Due to our lack of regularity, we cannot apply said tests directly to $v^{k+1}$ at $(x^0,t^0)$ and $(y^0,t^0)$, as $v^{k+1}$ is not a viscosity solution to the formal equation \eqref{eq: consec error}. To get around this, we will double the number of variables and apply the tests only then. To that end, consider the auxiliary function 
\begin{align*}
    \Psi^\ep(x_1,x_2,y_1,y_2,t): = u^{k+1}(x_1,t) &- u^k(x_2,t) - u^{k+1}(y_1,t) + u^k(y_2,t) \\
    &- \varphi(x_1,x_2,y_1,y_2,t), 
\end{align*}
where 
\[
\varphi(x_1,x_2,y_1,y_2,t): = \Phi(\abs{x_1 - y_1}, t) + \frac{\abs{x_1 - x_2}^2 + \abs{y_1 - y_2}^2}{\ep} + \frac{\eta}{T - t}. 
\]
For sufficiently small $\ep>0$, we have that there exists $(x_1^\ep, x_2^\ep, y_1^\ep, y_2^\ep,t^\ep)\in\T^4\times(0,T)$ such that 
\begin{align} \label{pos max after 4 variables}
    \max_{(x_1,x_2,y_1,y_2,t)} \Psi^\ep (x_1,x_2,y_1,y_2,t) = \Psi^\ep(x_1^\ep, x_2^\ep, y_1^\ep, y_2^\ep,t^\ep) >0.
\end{align}
It is standard with this penalization that we have 
\begin{enumerate}
    \item $\abs{x_1^\ep - x_2^\ep} \to 0 $ as $\ep\to 0^+$ up to a subsequence
    \item $\abs{y_1^\ep - y_2^\ep} \to 0 $ as $\ep\to 0^+$ up to a subsequence
    \item $(x_1^\ep,y_1^\ep,t^\ep) \to (x^0,y^0,t^0)$ as $\ep\to 0^+$ up to a subsequence
    \item $r^\ep : = \abs{x_1^\ep - y_1^\ep} < r^*$.
\end{enumerate}
By the fourth item, we have that 
\[
\phi(r^\ep) = \ell r^\ep - \frac{\kappa}{2}(r^\ep)^2.
\]

Now we will compute the gradient and Hessian of the test function $\varphi$ with the arguments $(x_1^\ep, x_2^\ep, y_1^\ep, y_2^\ep,t^\ep)$ omitted for simplicity of notation. 
\begin{itemize}
    \item $D_{x_1}\varphi = \norm{v^k_x}_\mu e^{\mu t^\ep} \left[\ell \frac{(x_1^\ep - y_1^\ep)}{\abs{x_1^\ep - y_1^\ep}}  - \kappa (x_1^\ep - y_1^\ep)\right] + \frac{2(x_1^\ep - x_2^\ep)}{\ep} =: R+P$
    \item $D_{x_2}\varphi = -\frac{2(x_1^\ep - x_2^\ep)}{\ep}=:-P$
    \item $D_{y_1}\varphi = -\norm{v^k_x}_\mu e^{\mu t^\ep} \left[\ell \frac{(x_1^\ep - y_1^\ep)}{\abs{x_1^\ep - y_1^\ep}}  - \kappa (x_1^\ep - y_1^\ep)\right] + \frac{2(y_1^\ep - y_2^\ep)}{\ep} = : -R + Q$
    \item $D_{y_2}\varphi = -\frac{2(y_1^\ep - y_2^\ep)}{\ep} = : -Q$
    \item $\varphi_t = \mu \norm{v^k_x}_\mu e^{\mu t^\ep} \left[ \ell \abs{x_1^\ep - y_1^\ep} - \frac{\kappa}{2}\abs{x_1^\ep - y_1^\ep}^2 \right] + \frac{\eta}{(T - t^\ep)^2}$
    \item $D^2 \varphi = \kappa \norm{v^k_x}_\mu e^{\mu t^\ep}\begin{pmatrix}
        -1 & 0 & 1 & 0 \\
        0 & 0 & 0 & 0 \\
        1 & 0 & -1 & 0 \\
        0 & 0 & 0 & 0 
    \end{pmatrix} + 
    \frac2\ep \begin{pmatrix}
        1 & -1 & 0 & 0 \\
        -1 & 1 & 0 & 0 \\
        0 & 0 & 1 & -1 \\
        0 & 0 & -1 & 1 
    \end{pmatrix}$
    
\end{itemize}
For clarity, we will use the $R,P,Q$ notation for the supergradient and subgradient from above. Moreover, denote the Hessian matrix $A: = D^2 \varphi(x_1^\ep, x_2^\ep, y_1^\ep, y_2^\ep, t^\ep)$ with the further decomposition 
\[
A: = \kappa \norm{v^k_x}_\mu e^{\mu t^\ep} A_1 + \frac{2}{\ep} A_2.
\]

We will now apply the parabolic Crandall--Ishii--Lions lemma or Theorem on Sums \cite{user}. Choose $\gamma >0$ such that $\gamma A<I$. Then there exist $b_1, b_2, b_3, b_4\in \R$ and $\X_1, \X_2, \Y_1, \Y_2\in \mathbb S^{1\times1}$ so that we have the following: 
the key inequality 
\begin{equation} \label{key inequality 4 var}
    \begin{pmatrix}
        \X_1 & 0& 0& 0 \\
        0 & -\X_2 & 0& 0\\
        0&0&-\Y_1 &0\\
        0&0&0& \Y_2
    \end{pmatrix}
    \le A + \gamma A^2,
\end{equation}
the superjet and subjet
\begin{equation} \label{sub/super jets 4 var}
\left\{
\begin{aligned} 
    &(b_1, R+P, \X_1)\in \psuperjet u^{k+1} (x_1^\ep, t^\ep), \quad (b_2, P, \X_2)\in \psubjet u^{k} (x_2^\ep, t^\ep), \\
    &(b_3, R-Q, \Y_1)\in \psubjet u^{k+1} (y_1^\ep, t^\ep), \quad (b_4, -Q, \Y_2)\in \psuperjet u^{k} (y_2^\ep, t^\ep)
\end{aligned}
\right.
\end{equation}
and, lastly, the time differential identity 
\begin{equation} \label{time jet 4 variable}
    b_1 - b_2 - b_3 + b_4 = \varphi_t(x_1^\ep, x_2^\ep , y_1^\ep, y_2^\ep,t^\ep).
\end{equation}

Now we can apply the viscosity subsolution and supersolution tests again. This gives rise to the four inequalities
\begin{equation} \label{sub/super tests 4 var}
\left\{
\begin{aligned} 
    &b_1 - a(u^k_x(x_1^\ep, t^\ep))\X_1 + c(x_1^\ep)\sqrt{1 + (R+P)^2} \le 0, \\
    &b_2 - a(u^{k-1}_x(x_2^\ep, t^\ep))\X_2 + c(x_2^\ep)\sqrt{1 + (P)^2} \ge 0, \\
    &b_3 - a(u^k_x(y_1^\ep,t^\ep))\Y_1 + c(y_1^\ep)\sqrt{1 + (R-Q)^2} \ge 0, \\
    &b_4 - a(u^{k-1}_x(y_2^\ep,t^\ep))\Y_2 + c(y_2^\ep) \sqrt{1 + (-Q)^2} \le 0.
\end{aligned}
\right.
\end{equation}
Combining all the tests in \eqref{sub/super tests 4 var} along with using the identity \eqref{time jet 4 variable} gives
\begin{align*}
    \varphi_t(x_1^\ep, x_2^\ep , y_1^\ep, y_2^\ep,t^\ep) \le &a(u^k_x(x_1^\ep, t^\ep))\X_1 - a(u^{k-1}_x(x_2^\ep, t^\ep))\X_2 + a(u^{k-1}_x(y_2^\ep,t^\ep))\Y_2 \\
    &- a(u^k_x(y_1^\ep,t^\ep))\Y_1 + c(x_2^\ep)\sqrt{1 + (P)^2} - c(x_1^\ep)\sqrt{1 + (R+P)^2} \\
    &+ c(y_1^\ep)\sqrt{1 + (R-Q)^2} - c(y_2^\ep) \sqrt{1 + (-Q)^2}.
\end{align*}
We will provide estimates on the diffusion terms first. Note that the negative curvature of the cutoff parabola will be important to deal with extra terms created from our estimates. In order to extract information on the generalized Hessians, it is standard to test against many vectors. Observe that the coefficient $\frac{2}{\ep}$ of the second matrix $A_2$ could be problematic if we are to send $\ep\to0^+$. Thus, for any meaningful estimates we will test against vectors of the form $\nu = (a,a,b,b)^T$ as 
\[
\nu^T A_2 \nu = 0.
\]
Indeed, $A_2 \nu = \vec0$. As a result we have the following: 
\begin{align*}
    \nu^T(A + \gamma A^2)\nu   &= \kappa\norm{v^k_x}_\mu e^{\mu t^\ep} \nu^T A_1\nu + \gamma(\kappa\norm{v^k_x}_\mu e^{\mu t^\ep})^2 \nu^T A_1^2\nu\\
    & = \left(-\kappa\norm{v^k_x}_\mu e^{\mu t^\ep} + 2\gamma (\kappa\norm{v^k_x}_\mu e^{\mu t^\ep})^2 \right) (a-b)^2.
\end{align*}
Thus, if $\gamma>0$ also satisfies 
\[
\gamma  \le \frac1{2\kappa\norm{v^k_x}_\mu }e^{-\mu t^\ep},
\]
then we have 
\begin{equation} \label{eq: quad form non pos}
    \nu^T(A + \gamma A^2)\nu  \le 0.
\end{equation}
On the other hand, for fixed $\ep>0$ and if $|a|,|b|\le1$ we have 
\begin{equation} \label{eq: quad form sharper}
    \begin{aligned}
    \nu^T(A + \gamma A^2)\nu &\le -\kappa\norm{v^k_x}_\mu e^{\mu t^\ep}(a - b)^2 + 8\gamma(\kappa\norm{v^k_x}_\mu e^{\mu t^\ep})^2\\
    & = -\kappa\norm{v^k_x}_\mu e^{\mu t^\ep}(a - b)^2 + O(\gamma).
    \end{aligned}
\end{equation}
Testing \eqref{key inequality 4 var} against the vector
\[
\nu_1 = \left(\sqrt{a(u^k_x(x_1^\ep,t^\ep))},\sqrt{a(u^k_x(x_1^\ep,t^\ep))}, -\sqrt{a(u^k_x(y_1^\ep,t^\ep))}, - \sqrt{a(u^k_x(y_1^\ep,t^\ep))}  \right)^T
\]
gives the inequality 
\begin{equation*} 
\begin{aligned} 
    a(u^k_x(x_1^\ep,t^\ep))[\X_1 - \X_2] &+ a(u^k_x(y_1^\ep,t^\ep))[-\Y_1 + \Y_2] \\
    &\le -\kappa\norm{v^k_x}_\mu e^{\mu t^\ep} \left(\sqrt{a(u^k_x(x_1^\ep,t^\ep))} + \sqrt{a(u^k_x(y_1^\ep,t^\ep))} \right)^2 + O(\gamma),
\end{aligned}
\end{equation*}
where we used the estimate \eqref{eq: quad form sharper}.
Since $a(u^k_x) \ge\lambda$ for every $k\in\N$, we have 
\begin{equation} \label{key test 1}
\begin{aligned} 
    a(u^k_x(x_1^\ep,t^\ep))[\X_1 - \X_2] + a(u^k_x(y_1^\ep,t^\ep))[-\Y_1 + \Y_2] \le -4 \lambda\kappa \norm{v^k_x}_\mu e^{\mu t^\ep} + O(\gamma).
\end{aligned}
\end{equation} 
Now consider the vector $\nu_2 = (1,1,0,0)^T$. Testing against \eqref{key inequality 4 var} with $\gamma>0$ sufficiently small, which gives estimate \eqref{eq: quad form non pos}, we have 
\begin{equation*}
    \X_1 - \X_2 \le0
\end{equation*}
Thus, $\X_1\le \X_2$. On the other hand, testing \eqref{key inequality 4 var} with the vector $\nu_3 = (0,0,1,1)^T$ along with estimate \eqref{eq: quad form non pos} gives
\[
-\Y_1 + \Y_2 \le0. 
\]
Let us recall Proposition \ref{prop: regularity}, i.e., for every $k\in\N$ we have $\norm{u^k_{xx}}_{\Li(\TT)}\le \cM$. Thus, as $\X_1,\Y_2$ and $\X_2,\Y_1$ lie in the superjet and subjet, respectively, we have that 
\begin{equation*}
   -\cM\le \X_1\le \X_2 \le \cM \text{ and } -\cM\le \Y_2\le \Y_1 \le \cM
\end{equation*}
It follows that we have the bounds on the generalized Hessians 
\begin{equation} \label {bounds for generalized hessians}
|\X_1|,|\X_2|,|\Y_1|,|\Y_2|\le \cM.
\end{equation}

Now we have the necessary estimates to deal with the diffusion terms. Observe that
\begin{align*}
    a(u^k_x(x_1^\ep, t^\ep))\X_1 &- a(u^{k-1}_x(x_2^\ep, t^\ep))\X_2 + a(u^{k-1}_x(y_2^\ep,t^\ep))\Y_2
    - a(u^k_x(y_1^\ep,t^\ep))\Y_1 \\
    & = a(u^k_x(x_1^\ep,t^\ep))[\X_1 - \X_2] + a(u^k_x(y_1^\ep,t^\ep))[-\Y_1 + \Y_2] \\
    & \qquad+ [a(u^k_x(x_1^\ep, t^\ep)) - a(u^{k-1}_x(x_2^\ep, t^\ep))]\X_2 \\
    & \qquad + [a(u_x^{k-1}(y_2^\varepsilon,t^\varepsilon))-a(u_x^k(y_1^\varepsilon,t^\varepsilon))]\Y_2\\
    & \le -4 \lambda\kappa \norm{v^k_x}_\mu e^{\mu t^\ep} + O(\gamma)+ \abs{a(u^k_x(x_1^\ep, t^\ep)) - a(u^{k-1}_x(x_2^\ep, t^\ep))}\abs{\X_2} \\ 
    & \qquad + \abs{a(u^k_x(y_1^\ep,t^\ep)) - a(u^{k-1}_x(y_2^\ep,t^\ep))}\abs{\Y_2}\\
    & \le -4 \lambda\kappa \norm{v^k_x}_\mu e^{\mu t^\ep} +O(\gamma) + \cM\abs{a(u^k_x(x_1^\ep, t^\ep)) - a(u^{k-1}_x(x_2^\ep, t^\ep))} \\ 
    & \qquad + \cM\abs{a(u^k_x(y_1^\ep,t^\ep)) - a(u^{k-1}_x(y_2^\ep,t^\ep))},
\end{align*}
where we used \eqref{key test 1} and \eqref{bounds for generalized hessians} in the last inequalities. Using the fact that the map $a(\cdot)$ is Lipschitz with Lipschitz constant at most 1, we further estimate 
\begin{align*}
    \abs{a(u^k_x(x_1^\ep, t^\ep)) - a(u^{k-1}_x(x_2^\ep, t^\ep))} &\le \abs{a(u^k_x(x_1^\ep, t^\ep)) - a(u^{k}_x(x_2^\ep, t^\ep))}  \\
    & \qquad + \abs{a(u^k_x(x_2^\ep, t^\ep)) - a(u^{k-1}_x(x_2^\ep, t^\ep))}\\
    & \le \cM \abs{x_1^\ep - x_2^\ep} + \abs{v^k_x(x_2^\ep,t^\ep)} \\
    & = \cM \abs{x_1^\ep - x_2^\ep} + e^{\mu t^\ep} e^{-\mu t^\ep}\abs{v^k_x(x_2^\ep,t^\ep)} \\
    &\leq \cM \abs{x_1^\ep - x_2^\ep} +e^{\mu t^\ep} e^{-\mu t^\ep}\norm{v^k_x(\cdot,t^\ep)}_{\Li(\T)} \\
    & \le \cM \abs{x_1^\ep - x_2^\ep} +\norm{v^k_x}_{\mu}e^{\mu t^\ep}.
\end{align*}
Similarly, we also have 
\begin{align*}
    \abs{a(u^k_x(y_1^\ep,t^\ep)) - a(u^{k-1}_x(y_2^\ep,t^\ep))} \le \cM \abs{y_1^\ep - y_2^\ep} +\norm{v^k_x}_{\mu}e^{\mu t^\ep}.
\end{align*}
Thus, applying these estimates we arrive at 
\begin{align*}
    a(u^k_x(x_1^\ep, t^\ep))\X_1 &- a(u^{k-1}_x(x_2^\ep, t^\ep))\X_2 + a(u^{k-1}_x(y_2^\ep,t^\ep))\Y_2
    - a(u^k_x(y_1^\ep,t^\ep))\Y_1 \\ 
    &\le (-4 \lambda\kappa + 2\cM) \norm{v^k_x}_\mu e^{\mu t^\ep} + O(\gamma)+ (\cM)^2 \left(\abs{x_1^\ep - x_2^\ep} + \abs{y_1^\ep - y_2^\ep}\right).
\end{align*}
Recall that our chosen curvature for the cutoff parabola is $\kappa = \frac{\cM}{2\lambda}$, and so it follows that 
\begin{equation} \label{diff estimate}
\begin{aligned} 
    a(u^k_x(x_1^\ep, t^\ep))\X_1 &- a(u^{k-1}_x(x_2^\ep, t^\ep))\X_2 + a(u^{k-1}_x(y_2^\ep,t^\ep))\Y_2
    - a(u^k_x(y_1^\ep,t^\ep))\Y_1 \\ 
    &\le (\cM)^2 \left[\abs{x_1^\ep - x_2^\ep} + \abs{y_1^\ep - y_2^\ep}\right] + O(\gamma).
\end{aligned}
\end{equation}
Now that we have dealt with the diffusion terms, we can focus on the lower order terms. For brevity, write 
\begin{equation*}
    \begin{aligned}
        F: = c(x_2^\ep)\sqrt{1 + (P)^2} - c(x_1^\ep)\sqrt{1 + (R+P)^2} 
    &+ c(y_1^\ep)\sqrt{1 + (R-Q)^2} \\
    &- c(y_2^\ep) \sqrt{1 + (-Q)^2}.
    \end{aligned}
\end{equation*}
Let us recall our notation $h(\cdot): = \sqrt{1 + (\cdot)^2}$. Since $|h'|\le1$, $h$ is 1-Lipschitz. Then, 
\begin{align*}
    F &= [c(x_2^\ep) - c(x_1^\ep)]h(P) + c(x_1^\ep)[h(P) - h(R+P)] + [c(y_1^\ep) - c(y_2^\ep)]h(-Q) \\
    & \qquad+ c(y_1^\ep) [h(R-Q) - h(-Q)] \\
    & \le \norm{c_x}_{\Li(\T)} \left( \abs{x_1^\ep - x_2^\ep}\abs{h(P)} + \abs{y_1^\ep - y_2^\ep}\abs{h(-Q)} \right) + c(x_1^\ep)[h(P) - h(R+P)] \\
    & \qquad+ c(y_1^\ep) [h(R-Q) - h(-Q)] \\
    &\le \norm{c_x}_{\Li(\T)}h(\cL) \left( \abs{x_1^\ep - x_2^\ep} + \abs{y_1^\ep - y_2^\ep} \right) + c(x_1^\ep)[h(P) - h(R+P)] \\
    & \qquad+ c(y_1^\ep) [h(R-Q) - h(-Q)].
\end{align*}
Here we used spatial differentiability of $u^k$, which identifies each spatial supergradient and subgradient with $u_x^k$. On the other hand, we observe that
\begin{align*}
    h(P) - h(R+P) = (-R) \int_0^1 h^\prime(P + sR)\,ds =: (-R) I_1
\end{align*}
and 
\[
h(R-Q) - h(-Q) = (R) \int_0^1 h^\prime(-Q + sR)\,ds = : R I_2,
\]
with $h^\prime(\cdot) = \frac{(\cdot)}{\sqrt{1 + (\cdot)^2}}$. Hence, 
\begin{align*}
    c(x_1^\ep)[h(P) - h(R+P)] &+ c(y_1^\ep) [h(R-Q) - h(-Q)] = R[c(y_1^\ep)I_2 - c(x_1^\ep)I_1].
\end{align*}

Let us estimate this difference by
\begin{align*}
    \abs{c(y_1^\ep)I_2 - c(x_1^\ep)I_1} &= \abs{[c(y_1^\ep) - c(x_1^\ep)]I_2 + c(x_1^\ep)[I_2 - I_1]} \\
    & \le \norm{c_x}_{\Li(\T)}\abs{x_1^\ep - y_1^\ep}\abs{I_2} + \norm{c}_{\Li(\T)}\abs{I_2 - I_1} \\
    &\le \norm{c_x}_{\Li(\T)}\abs{x_1^\ep - y_1^\ep} + \norm{c}_{\Li(\T)}\abs{I_2 - I_1}. 
\end{align*}
Isolating the integral terms and using a quick Lipschitz estimate gives
\begin{align*}
    \abs{I_2 - I_1} &\le \int_0^1\abs{h^{\prime}(-Q +sR) - h^\prime(P +sR)}\,ds \le \int_0^1 \norm{h^{\prime\prime}}_{\Li(\R)}\abs{P+Q}\,ds \\
    & \le \abs{P+Q},
\end{align*}
where we used the fact that $\abs{h^{\prime\prime}(\cdot)}\le \frac{1}{(1+ (\cdot)^2)^{3/2}}\le 1$. Recall that we have that $u^k$ is differentiable in space and \eqref{sub/super jets 4 var}, thus 
\[
u^k_x(x_2^\ep,t^\ep) = P \quad \text{ and } \quad u^k_x(y_2^\ep,t^\ep) = -Q.
\]
It follows then that 
\[
\abs{I_2 - I_1} \le \abs{u^k_x(x_2^\ep,t^\ep) - u^k_x(y_2^\ep,t^\ep)} \le \norm{u^k_{xx}}_{\Li(\TT)} \abs{x_2^\ep - y_2^\ep} \le \cM \abs{x_2^\ep - y_2^\ep}
\]
by Proposition \ref{prop: regularity}. Putting all this together we have 
\begin{align*}
    F &\le \norm{c_x}_{\Li(\T)}\sqrt{1+(\cL)^2} \left(\abs{x_1^\ep - x_2^\ep} + \abs{y_1^\ep - y_2^\ep} \right) \\
    & \qquad+ \abs{R} \left(\norm{c_x}_{\Li(\T)}\abs{x_1^\ep - y_1^\ep} + \norm{c}_{\Li(\T)}\cM\abs{x_2^\ep - y_2^\ep} \right).
\end{align*}
Lastly, we have the estimate 
\begin{align*}
    \abs{R} \le \abs{\norm{v^k_x}_\mu e^{\mu t^\ep} \left [-\ell\frac{(x_1^\ep - y_1^\ep)}{\abs{x_1^\ep - y_1^\ep}}  + \kappa (x_1^\ep - y_1^\ep) \right]} \le \ell \norm{v^k_x}_\mu e^{\mu t^\ep}, 
\end{align*}
as the slope of the cutoff parabola is bounded above by the linear slope $\ell$. In summary, we have 
\begin{align*}
    \varphi_t(x_1^\ep, x_2^\ep, y_1^\ep, y_2^\ep,t^\ep) &\le (\cM)^2 \left[\abs{x_1^\ep - x_2^\ep} + \abs{y_1^\ep - y_2^\ep}\right] +O(\gamma)\\
    & + \norm{c_x}_{\Li(\T)}\sqrt{1+(\cL)^2} \left(\abs{x_1^\ep - x_2^\ep} + \abs{y_1^\ep - y_2^\ep} \right) \\
    & + \ell \norm{v^k_x}_\mu e^{\mu t^\ep} \left(\norm{c_x}_{\Li(\T)}\abs{x_1^\ep - y_1^\ep} + \norm{c}_{\Li(\T)}\cM\abs{x_2^\ep - y_2^\ep} \right).
\end{align*} 
Recall that 
\[
\varphi_t(x_1^\ep, x_2^\ep, y_1^\ep, y_2^\ep,t^\ep) =  \mu \norm{v^k_x}_\mu e^{\mu t^\ep} \left[ \ell \abs{x_1^\ep - y_1^\ep} - \frac{\kappa}{2}\abs{x_1^\ep - y_1^\ep}^2 \right] + \frac{\eta}{(T - t^\ep)^2}. 
\]
Using the fact that $\phi(r) \ge \frac{\ell}{2}r$ for all $r\le r^*$ gives 
\[
\varphi_t(x_1^\ep, x_2^\ep, y_1^\ep, y_2^\ep,t^\ep) \ge \mu \norm{v^k_x}_\mu e^{\mu t^\ep}  \frac{\ell}{2} \abs{x_1^\ep - y_1^\ep} + \frac{\eta}{(T - t^\ep)^2}. 
\] 
Therefore, 
\begin{align*}
    \frac{\mu \ell}{2} \norm{v^k_x}_\mu e^{\mu t^\ep}\abs{x_1^\ep - y_1^\ep} &+ \frac{\eta}{(T - t^\ep)^2} \\ &\le (\cM)^2 \left[\abs{x_1^\ep - x_2^\ep} + \abs{y_1^\ep - y_2^\ep}\right] +O(\gamma)\\
    & + \norm{c_x}_{\Li(\T)}\sqrt{1+(\cL)^2} \left(\abs{x_1^\ep - x_2^\ep} + \abs{y_1^\ep - y_2^\ep} \right) \\
    & + \ell \norm{v^k_x}_\mu e^{\mu t^\ep} \left(\norm{c_x}_{\Li(\T)}\abs{x_1^\ep - y_1^\ep} + \norm{c}_{\Li(\T)}\cM\abs{x_2^\ep - y_2^\ep} \right).
\end{align*}
Send $\gamma\to 0^+$, then send $\ep\to 0^+$ up to the subsequence, which results in 
\begin{align*}
     \frac{\eta}{(T - t^0)^2} \le \abs{x^0 - y^0} \ell \norm{v^k_x}_\mu e^{\mu t^0} \left[ \left(\norm{c_x}_{\Li(\T)} + \norm{c}_{\Li(\T)}\cM \right) - \frac{\mu}{2}\right]. 
\end{align*}
However, by our choice of $\mu>0$, this gives the contradiction 
\[
\frac{\eta}{(T - t^0)^2} \le 0.
\]

Thus, 
\[
u^{k+1}(x,t) - u^k(x,t) - u^{k+1}(y,t) + u^k(y,t) \le \Phi(\abs{x-y},t) + \frac{\eta}{T - t}
\]
for all $x,y\in\T $ and $t\in (0,T)$. This holds for all $\eta>0$ sufficiently small, and so, sending $\eta\to0^+$ gives 
\begin{align*}
u^{k+1}(x,t) - u^k(x,t) - u^{k+1}(y,t) + u^k(y,t) &\le \Phi(\abs{x-y},t) = e^{\mu t} \norm{v^k_x}_\mu \phi(\abs{x-y}) \\
& \le e^{\mu t} \norm{v^k_x}_\mu \ell \abs{x-y}.
\end{align*}

Again by continuity, this holds for $t=T$. By a symmetric argument, we get the reverse inequality and we have our desired result.     
\end{proof}

One may observe that we cannot expect to make the constant on the right hand side of \eqref{lip bound for grad consec} arbitrarily small by increasing the discount parameter $\mu$. The remedy is that we match the norms on both sides of the inequality. This is how we will eliminate the exponential factor. Indeed see the following lemma:

\begin{lem}
Let $\mu = \max\left\{\frac{8(\cM)^2}{\lambda}, 2\left(\norm{c_x}_{\Li(\T)} + \norm{c}_{\Li(\T)} \cM \right) \right\}$. Then, we have the contraction 
\begin{equation} \label{mu contraction}
    \norm{v^{k+1}_x}_{\mu} \le \frac{1}{2} \norm{v^k_x}_\mu
\end{equation}
for all $k$.
\end{lem}
\begin{proof}
    We begin by recalling inequality \eqref{pointwise lip for grad consec} from Lemma \ref{lem lip for grad consec}, i.e., 
    \begin{equation*}
        \abs{v^{k+1}(x,t) - v^{k+1}(y,t)} \le e^{\mu t} \norm{v^k_x}_\mu \cM \left(\frac{2}{\lambda\mu} \right)^{1/2} \abs{x - y}.
    \end{equation*}
    Multiplying this inequality by the exponential factor $e^{-\mu t}$ gives
    \begin{equation*}
        \abs{e^{-\mu t}v^{k+1}(x,t) - e^{-\mu t}v^{k+1}(y,t)} \le \norm{v^k_x}_\mu \cM \left(\frac{2}{\lambda\mu} \right)^{1/2} \abs{x - y}.
    \end{equation*}
    Denote the function $V(x,t): = e^{-\mu t} v^{k+1}(x,t)$. It follows then that
    \[
    \norm{V_x}_{\Li(\TT)} \le \norm{v^k_x}_\mu \cM \left(\frac{2}{\lambda\mu} \right)^{1/2}.
    \]
    Observe that 
    \[
    \norm{V_x}_{\Li(\TT)} = \sup_{t\in[0,T]} \norm{V_x(\cdot,t)}_{\Li(\T)} = \sup_{t\in[0,T]} \norm{e^{-\mu t}v^{k+1}_x(\cdot,t)}_{\Li(\T)} = \norm{v^{k+1}_x}_\mu.
    \]
    With our choice of the parameter $\mu$, we conclude with the desired result.

\end{proof}

\begin{rem}
    One may observe that if we want the contraction constant to be some $q\in(0,1)$, then we can modify our discount parameter $\mu$ to be 
    \[
    \mu = \max\left\{\frac{2(\cM)^2}{\lambda q^2} , 2\left(\norm{c_x}_{\Li(\T)} + \norm{c}_{\Li(\T)} \cM \right) \right\},
    \]
    which gives $\norm{v^{k+1}_x}_{\mu} \le q \norm{v^k_x}_\mu$.
    
\end{rem}

\subsection{Proof of the main theorem}

We now prove Theorem \ref{thm main}.

\begin{proof}[Proof of Theorem \ref{thm main}]
\emph{(i) Well-posedness and uniform regularity.}
This is Proposition \ref{prop: regularity}.

\emph{(ii) Consecutive errors.}
By \eqref{mu contraction}, we have the inductive estimate 
\[
\norm{v^{k+1}_x}_{\mu} \le 2^{-k} \norm{v^1_x}_\mu, 
\]
where $v^1:= u^1 - g$. Multiplying this inequality by the exponential factor $e^{\mu T}$ and recalling the norm equivalence \eqref{equivalent norm} we have 
\[
\norm{v^{k+1}_x}_{\Li(\TT)}  = \norm{u^{k+1}_x - u^k_x}_{\Li(\TT)} \le 2^{-k} e^{\mu T} \norm{v^1_x}_\mu \le 2^{-k} e^{\mu T} \norm{v^1_x}_{\Li(\TT)}.
\]
Moreover, using \eqref{bound for v} from Lemma \ref{bound for consec error} and the previous inequality we get 
\begin{equation*}
    \norm{v^{k+1}}_{\Li(\TT)} \le \cM T \norm{v^k_x}_{\Li(\TT)} \le 2^{-(k-1)} \cM T e^{\mu T} \norm{v^1_x}_{\Li(\TT)}. 
\end{equation*}

In order to get an error estimate that does not depend directly on the policy $u^1$, we can use the uniform-in-$k$ Lipschitz bound in Proposition \ref{prop: regularity} giving 
\begin{equation*}
    \norm{v^1_x}_{\Li(\TT)} \le \norm{u^1_x}_{\Li(\TT)} + \norm{g_x}_{\Li(\T)}  \le 2 \cL.
\end{equation*}
Hence, setting $C =2 \cL e^{\mu T} \left( 2 \cM T + 1 \right)$, we have our desired result. 

Now that we have proven the geometric convergence rate of the consecutive error of policies, we can discuss the existence of the limiting policy. 

\emph{(iii) Convergence and true error.} By Theorem \ref{thm main}(ii), we have that the sequence of improving policies $\{u^k\}_{k\in\N}$ is Cauchy in $C([0,T];C^1(\T))$. Therefore, there exists a unique $u\in C([0,T];C^1(\T))$ such that 
\[
\lim_{k\to\infty} u^k  = u \quad \text{ in } C([0,T];C^1(\T)). 
\]
Moreover, we have that 
\begin{align*}
\abs{u_{x}(x,t) - u_x(y,t)}  =  \lim_{k\to\infty} \abs{u^k_{x}(x,t) - u^k_x(y,t)}  &\le \lim_{k\to\infty} \cM\abs{x-y} \\
& =\cM\abs{x-y}.
\end{align*}
Thus, $\norm{u_{xx}}_{\Li(\TT)}\le \cM$. Similarly, for $\cB = \cM + \norm{c}_{\Li(\T)}\sqrt{1+ \cL^2}$ we have 
\[
\norm{u_t}_{\Li(\TT)}\le \cB.
\]
We now show that the limit $u$ is a viscosity solution to \eqref{cauchy}. Denote the iterative operator for $k\ge1$ and limit operator by 
\[
F_k(x,t,p,\X): = - a(u^k_x(x,t))\X + c(x)\sqrt{1 + p^2}
\]
and 
\[
F(x,t,p,\X): = -a(p)\X + c(x)\sqrt{1+p^2}.
\]
Then, by Proposition \ref{prop: regularity} we have
\[
u^{k+1}_t + F_k(x,t,u^{k+1}_x,u^{k+1}_{xx})  = 0
\]
in the viscosity sense. Now suppose that $\varphi\in C^\infty(\TT)$ touches $u$ from above at some point $(x_0,t_0)$. Without loss of generality, we may assume that $t_0\in(0,T)$. Otherwise, we introduce a perturbative penalization as we have done before. Since $u^{k+1} \to u$ uniformly on $\overline\TT$ as $k\to\infty$, we have that $\varphi$ touches $u^{k+1}$ at some $(x_k,t_k)$ nearby. Moreover, we have that $(x_k,t_k) \to (x_0,t_0)$ as $k\to\infty$. Then, we have by the subsolution test for $u^{k+1}$
\[
\varphi_t(x_k,t_k) + F_k(x_k,t_k,\varphi_x,\varphi_{xx} ) \le0.
\]
Sending $k\to\infty$ gives 
\[
\varphi_t(x_0,t_0) + F(x_0,t_0,u_x,\varphi_{xx} ) \le0.
\]
Thus, $u$ is a viscosity subsolution to \eqref{cauchy}. The supersolution property is proved similarly. Hence, $u$ is the unique viscosity solution to \eqref{cauchy}, where we used the comparison principle.  

Lastly, we prove the true-error estimate \eqref{main:true-error}. To that end, consider for fixed $k\in\N$ and $K \geq k+1$ the telescoping sums
\begin{equation*}
u^K = u^{k+1} + \sum_{j=k+1}^{K-1} (u^{j+1} - u^j) \quad \text{and} \quad u^K_x = u^{k+1}_x + \sum_{j=k+1}^{K-1} (u^{j+1}_x - u^j_x).
\end{equation*}
It then follows that 
\begin{align*}
\norm{u^{k+1} - u^K}_{X_T} &= \norm{\sum_{j=k+1}^{K-1} (u^{j+1} - u^j)}_{\Li(\TT)} + \,\norm{\sum_{j=k+1}^{K-1} (u^{j+1}_x - u^j_x)}_{\Li(\TT)}\\
&\le \sum_{j=k+1}^{K-1} \left( \norm{u^{j+1} - u^j}_{\Li(\TT)}  +\norm{u^{j+1}_x - u^j_x}_{\Li(\TT)} \right) \\
& \le \sum_{j=k+1}^{K-1} 2^{-j }C
\end{align*}
by \eqref{thm eqn consec error convergence} in Theorem \ref{thm main}(ii). Factoring out $2^{-(k+1)}C$ gives 
\[
\norm{u^{k+1} - u^K}_{X_T} \le 2^{-(k+1)}C \sum_{j=0}^{(K-1)-(k+1)} 2^{-j}.
\]
Thus, sending $K\to \infty$ gives 
\[
\norm{u^{k+1} - u}_{X_T} \le 2^{-(k+1)}C \sum_{j=0}^{\infty} 2^{-j} = 2^{-k}C
\]
and we are done.
\end{proof}

\begin{cor}[A posteriori error estimate]\label{cor:aposteriori}
Under the hypotheses of Theorem \ref{thm main}, let $\mu>0$ be such that the contraction \eqref{mu contraction} holds. Then, for every $k\geq1$, with $v^{k+1}=u^{k+1}-u^k$,
\begin{equation}\label{aposteriori:mu error}
 \norm{u^{k+1} - u}_{\mu} + \norm{u^{k+1}_x - u_x}_{\mu}
 \leq \left(1+\frac{2\cM}{\mu}\right)
          \norm{v_x^{k+1}}_{\mu}.
\end{equation}
Moreover, we have 
\begin{equation}\label{aposteriori:error}
 \norm{u^{k+1} - u}_{X_T}
 \leq e^{\mu T}\left(1+\frac{2\cM}{\mu}\right)
          \norm{v_x^{k+1}}_{\Li(\TT)}.
\end{equation}
\end{cor}

\begin{proof}
By \eqref{mu contraction}, for $m\geq0$,
\[
 \|v_x^{k+1+m}\|_\mu\leq2^{-m}\norm{v_x^{k+1}}_\mu.
\]
The telescoping series for the limit and the weighted value estimate
\eqref{bound for v to mu} therefore give
\begin{align*}
 \norm{u_x^{k+1} - u_x}_\mu
 &\leq\sum_{m=1}^\infty\norm{v_x^{k+1+m}}_\mu
 \leq \norm{v_x^{k+1}}_\mu
 \end{align*}
 and 
 \begin{align*}
 \norm{u^{k+1} - u}_\mu
 &\leq\sum_{m=1}^\infty\norm{v^{k+1+m}}_\mu\\
 &\leq\frac{\cM}{\mu}\sum_{m=0}^\infty\norm{v_x^{k+1+m}}_\mu
 \leq\frac{2\cM}{\mu}\norm{v_x^{k+1}}_\mu.
\end{align*}
Combining the two inequalities gives \eqref{aposteriori:mu error}. Using \eqref{equivalent norm} for both terms and adding together proves \eqref{aposteriori:error}.
\end{proof}

These estimates give stopping criteria for exact iterates in terms of a consecutive gradient error with respect to each norm. 



\section*{Acknowledgments}

The author would like to thank Professor Hung Tran for valuable feedback. The project started in Fall 2025. The author did all the work including ideas and computations himself. In the finishing steps, the author used ChatGPT 6.0 to check the arguments and polish the writing. 


\end{document}